\documentclass[11pt,reqno,letterpaper]{amsart}
\usepackage[T1]{fontenc}
\usepackage{lmodern,amssymb,microtype}
\usepackage[textwidth=6.38in,textheight=8.94in,centering,headsep=14pt]{geometry}
\usepackage[hidelinks,pdftitle={Embedded minimal hypertori with O(p) x O(q) symmetry}]{hyperref}
\allowdisplaybreaks[1]
\newtheorem{theorem}{Theorem}[section]
\newtheorem{lemma}[theorem]{Lemma}
\newtheorem{question}[theorem]{Question}
\newtheorem{corollary}[theorem]{Corollary}
\newtheorem{proposition}[theorem]{Proposition}
\newcommand{\Orth}{\mathrm{O}}
\newcommand{\doi}[1]{\href{https://doi.org/#1}{doi:#1}}
\numberwithin{equation}{section}
\DeclareMathOperator{\sech}{sech}
\DeclareMathOperator{\arctanh}{arctanh}
\newcommand{\R}{\mathbb R}
\newcommand{\sph}{\mathbb S}
\newcommand{\arx}[1]{\href{https://arxiv.org/abs/#1}{\mbox{arXiv:#1}}}
\title[Embedded minimal hypertori]{Embedded minimal hypertori with $\Orth(p)\times\Orth(q)$ symmetry}
\author{Qing-Ming Cheng, Junqi Lai and Guoxin Wei}
\address{Qing-Ming Cheng \newline
\indent
Mathematical Science Research Center, \newline 
\indent Chongqing University of Technology, Chongqing 400054, P. R. China. 
\vskip 1mm
\indent
Osaka Central  Advanced Mathematical Institute \newline
\indent
Osaka Metropolitan University, Osaka 558-8585, Japan. \newline
\indent qingmingcheng@yahoo.com, chengqingming@cqut.edu.cn }
\address{Junqi Lai \newline
\indent School of Mathematics and Statistics, \newline
\indent Guilin University of Technology, Guilin, 541006 P. R. China. \newline  
\indent 2019021668@m.scnu.edu.cn }

\address{Guoxin Wei \newline
\indent   School of Mathematical Sciences, \newline 
\indent  South China Normal University, Guangzhou 510631, P. R. China. \newline 
\indent weiguoxin@tsinghua.org.cn}

\begin{document}
\begin{abstract}
In this paper, we prove that for $p,q\geq2$, there exists a unique embedded minimal hypersurface in~$\sph^{p+q}$ invariant under the standard action of~$\Orth(p)\times\Orth(q)$ and diffeomorphic to~$\sph^{p-1}\times\sph^{q-1}\times\sph^1$. In particular, we answer the equivariant uniqueness question of Carlotto and Schulz \cite{CS}. We prove that the corresponding metric on the orbit space admits exactly one simple closed geodesic up to reparametrization for all real multiplicities~$m,k\geq1$.
\end{abstract}

\maketitle

\section{Introduction and main result}

Let~$p,q\geq2$  and let~$G_{p,q}=\Orth(p)\times\Orth(q)$ act on~$\sph^{p+q}\subset\R^p\oplus\R^q\oplus\R$ by
\begin{equation}\label{eq:action}
 (U,V)\cdot(\xi,\eta,z)=(U\xi,V\eta,z)\,,\qquad (U,V)\in G_{p,q}\,.
\end{equation}
Denote by~$E$ the equator~$\{z=0\}$.

For~$n\geq2$, Carlotto and Schulz~\cite{CS} constructed a minimal embedding of~$\sph^{n-1}\times\sph^{n-1}\times\sph^1$ into the unit sphere~$\sph^{2n}$. It is invariant under~$G_{n,n}$. Firester and Tsiamis~\cite{FT} and Lai and Wei~\cite{LW} constructed a minimal embedding of~$\sph^{p-1}\times\sph^{q-1}\times\sph^1$ into the unit sphere~$\sph^{p+q}$ for arbitrary~$p,q\geq2$. In \cite{CS}, Carlotto and Schulz raised the following question:

\begin{question}
For $n\geq2$, Minimal embedding of $\sph^{n-1}\times\sph^{n-1}\times\sph^1$ in $\sph^{2n}$ should be unique in the class of ~$\Orth(n)\times\Orth(n)$-equivariant maps?
\end{question}

In this paper, we consider the fixed action~\eqref{eq:action} and prove the following result.

\begin{theorem}\label{thm:main}
For $p,q\geq2$, there exists exactly one compact embedded minimal hypersurface in~$\sph^{p+q}$ invariant under~$\Orth(p)\times\Orth(q)$ and diffeomorphic to~$\sph^{p-1}\times\sph^{q-1}\times\sph^1$.
\end{theorem}

As a special case of Theorem~\ref{thm:main}, we answer the question of Carlotto and Schulz~\cite{CS}.
\begin{corollary}
Minimal embedding of $\sph^{n-1}\times\sph^{n-1}\times\sph^1$ in $\sph^{2n}$ should be unique in the class of ~$\Orth(n)\times\Orth(n)$-equivariant maps for any $n\geq2$.
\end{corollary}

To prove Theorem~\ref{thm:main}, we consider a more general problem on the strip~$\mathcal S=\R\times(0,\pi/2)$. For $m,k\geq1$, put
\begin{equation*}
 \omega(X,Y)=\sech^{m+k+1}X\cos^mY\sin^kY\,.
\end{equation*}
For~$m=p-1$ and~$k=q-1$, the length of a simple closed curve in the metric~$\omega^2(dX^2+dY^2)$ is, up to a constant factor, the area of its inverse image under the orbit map. In Proposition~\ref{thm:real} we prove that this metric admits exactly one simple closed geodesic up to reparametrization. Its part in~$X>0$ is a strictly concave graph~$X=g(Y)$, and the other half is its reflection in~$X=0$. The two values of~$Y$ at the equator depend smoothly on~$(m,k)$.

We give a brief description of the proof. In Section~\ref{sec:cut} we prove that an arbitrary simple closed profile meets the equator at exactly two points and consists of two graphs over the~$X$-axis between its vertical tangencies. Comparing these graphs with Clifford hypersurfaces and with each other, we show in Section~\ref{sec:angles} that~$Y$ has only one maximum and one minimum. This allows us to write the two arcs between these extrema as graphs over the~$Y$-axis. In Section~\ref{pw:section} we prove that they are symmetric with respect to~$E$.

For~$m\ne k$ the interchange of the two sphere factors changes the equation. We start two arcs at~$(0,\lambda_-)$ and~$(0,\lambda_+)$ with the same initial tangent~$(1,0)$ and vary~$\lambda_-,\lambda_+$ independently. Let~$(H_-,c_-)$ and~$(H_+,c_+)$ be the coordinates of their first vertical tangencies. At a matching pair the essential inequality is
\begin{equation*}
 H_+'c_-'-H_-'c_+'<0\,,
\end{equation*}
where each prime denotes differentiation with respect to the initial value of~$Y$ on the corresponding arc. In Sections~\ref{sec:strip}--\ref{sec:sign} we prove this inequality by estimating the width of the profile and comparing Jacobi fields. Our reflection and shooting arguments are motivated by the work of Perdomo and Wei~\cite{PW} on rotational self-shrinkers. In Section~\ref{sec:close} we prove compactness and show that the number of simple closed profiles remains constant as we vary the multiplicities from~$(1,1)$ to~$(m,k)$.\\

\noindent\textbf{Disclosure of AI assistance.} The authors used OpenAI to assist in preparing the manuscript. The authors take full responsibility for the content of this paper.

\section{Related constructions and invariant profiles}\label{sec:cut}

Firester and Tsiamis~\cite[Theorems~1.1 and~1.2]{FT} obtained minimal hypertori by doubling the links of free boundary minimal cones. Lai and Wei~\cite[Theorem~1.1 and Remark~1.2]{LW} constructed minimal hypersurfaces in round spheres by means of isoparametric foliations. In the case of the product foliation the regular leaves are
\begin{equation*}
 M_\theta=\sph^{p-1}(\cos\theta)\times\sph^{q-1}(\sin\theta)\subset\sph^{p+q-1}\,,\qquad 0<\theta<\pi/2\,.
\end{equation*}
At a fixed height~$|z|<1$, the copy of~$M_\theta$ of radius~$\sqrt{1-z^2}$ is one~$G_{p,q}$-orbit. Hence Theorem~\ref{thm:main} identifies the two constructions for fixed coordinate blocks. When~$p=q$, they give the hypersurface of Carlotto and Schulz~\cite[Theorem~1.1]{CS}.

Wang, Wang and Zhou~\cite[Theorem~1.2 and Remark~1.4]{WWZ} constructed an embedded minimal three-torus in~$\sph^4$ by an equivariant min-max method. The circle in their construction acts by simultaneous rotation of the two coordinate planes. Invariance under this circle alone does not imply invariance under~$G_{2,2}$.

For the action~\eqref{eq:action}, Cheng, Lai and Wei~\cite[Theorem~1.2]{CLW} proved that a~$G_{p,q}$-invariant embedded minimal hypersphere is equatorial if~$p,q\geq4$. The topological distinction already occurs in the orbit space. For a hypersphere the quotient is an interval with endpoints on different faces~\cite[Lemma~4.1]{CLW}. For a hypertorus the quotient lies entirely in the principal region.

For equal multiplicities, Nifa~\cite[Definition~1.1 and Theorem~1.2]{Nifa} proved uniqueness and nondegeneracy of the normalized monotone quarter of the profile for real multiplicity at least two and for multiplicity one. The normalization prescribes an initial symmetry line and a first exit condition. For graphical doubles with integral multiplicities, including unequal ones, Nifa~\cite[Corollary~6.2]{Nifa} also determined the first positive Laplace eigenvalue and its eigenspace. In his notation, the graph in Proposition~\ref{thm:real} corresponds to~$\tau=\sin Y$ and~$F(\tau)=\sinh g(Y)$.

For the product foliation, Zhang~\cite[\S5.1, Definition~5.1 and Proposition~5.2]{Zhang} proved strict concavity and uniform estimates for the size of the profile and its distance from the two faces, assuming an admissible half-arc with integral multiplicities. In his notation one takes~$q=1$, $(a,b)=(k,m)$ and~$(\xi,v)=(-X,Y)$ on the half with~$X<0$. In Proposition~\ref{thm:real} we start with an arbitrary simple closed geodesic. We prove strict convexity and equatorial symmetry before estimating the width of the profile.

\subsection{The topology of the quotient}

Set~$m=p-1$, $k=q-1$, $N=m+k$ and~$d=N+1$. Consider the map
\begin{equation*}
 \pi(\xi,\eta,z)=(|\xi|,|\eta|,z)=(a,b,z)\in\sph^2\,,\qquad a,b\geq0\,.
\end{equation*}
Its fibers are precisely the~$G_{p,q}$-orbits. In particular~$\Sigma/G_{p,q}$ is homeomorphic to~$\pi(\Sigma)$ for any compact invariant hypersurface~$\Sigma$.

\begin{lemma}[The principal orbits]\label{lem:top}
Let~$\Sigma$ be a hypersurface as in Theorem~\ref{thm:main}. Then~$\pi(\Sigma)$ is a simple closed curve in~$\{a>0,\ b>0\}$.
\end{lemma}
\begin{proof}
As in the proof of~\cite[Lemma~4.1]{CLW}, we first examine the singular orbits. At either pole the tangent representation of~$G_{p,q}$ on~$\R^p\oplus\R^q$ has no invariant line. Since the normal line of~$\Sigma$ would be invariant, $\Sigma$ avoids the poles. Where~$ab>0$ the two directions~$\xi/a,\eta/b$ give a global trivialization of the orbits. In these coordinates~$\Sigma$ is locally the product of a regular curve and~$\sph^m\times\sph^k$.

Suppose~$a=0$ and~$b>0$. The normal line is orthogonal to the orbit and invariant under the first~$\Orth(p)$. It is therefore tangent to the face~$a=0$. Locally~$\Sigma$ is a graph in this direction over the first block and the orbit. Its graph function depends only on~$|\xi|$. Hence this point gives a boundary point of~$\pi(\Sigma)$. The same argument applies to~$b=0$.

Thus~$\pi(\Sigma)$ is a compact connected one-manifold. If it is an interval, one sphere factor collapses at each end. By the trivialization above, different collapsing factors give the join~$\sph^m*\sph^k=\sph^{m+k+1}$. If the same factor collapses at both ends, we obtain~$\sph^{m+1}\times\sph^k$ or~$\sph^m\times\sph^{k+1}$. The first Betti number is thus~$0$, $\mathbf1_{\{k=1\}}$ or~$\mathbf1_{\{m=1\}}$, respectively. Each is smaller than~$1+\mathbf1_{\{m=1\}}+\mathbf1_{\{k=1\}}$, the first Betti number of~$\sph^m\times\sph^k\times\sph^1$. This is a contradiction.
\end{proof}

\subsection{The profile equation}
For~$ab>0$ take~$0<r<\pi$ and~$0<Y<\pi/2$ such that
\begin{equation*}
 (a,b,z)=(\sin r\cos Y,\sin r\sin Y,\cos r)\,.
\end{equation*}
The quotient metric is~$dr^2+\sin^2r\,dY^2$. The equator~$E$ is given by~$r=\pi/2$. As in the reduction of Hsiang and Lawson~\cite[Theorem~2]{HL}, the volume of a principal orbit occurs as a weight in the length functional. For this action we give the calculation in conformal coordinates. Put~$X=\log\cot(r/2)$. Then
\begin{equation}\label{eq:pq-coord}
 z=\tanh X\,,\qquad a=\sech X\cos Y\,,\qquad b=\sech X\sin Y\,,\qquad 0<Y<\pi/2\,.
\end{equation}
Writing~$\xi=a\xi_0$ and~$\eta=b\eta_0$, with~$|\xi_0|=|\eta_0|=1$, we obtain
\begin{equation*}
 g_{\sph^{p+q}}=\sech^2 X\,(dX^2+dY^2)+a^2g_{\sph^m}+b^2g_{\sph^k}\,.
\end{equation*}
Consequently the area of the lift of a curve~$\gamma$ divided by~$|\sph^m||\sph^k|$ is
\begin{equation}\label{eq:pq-weight}
 \int_\gamma\omega\,d\sigma\,,\qquad
 \omega=\sech^d X\cos^mY\sin^kY\,,
\end{equation}
where~$\sigma$ is Euclidean arclength in the~$(X,Y)$-plane. In the coordinates of~\cite[\S3.1]{CLW} we have~$Y=\theta$ and~$dX=-dr/\sin r$. For~$m=k$, the coordinates in~\cite[\S3.1]{Nifa} are~$X$ and~$\pi/4-Y$.

The lift is minimal if and only if~$\gamma$ is stationary for~\eqref{eq:pq-weight}. In fact, the mean curvature vector of the lift is equivariant and orthogonal to the orbits. Its product with any nonnegative smooth function of compact support on the curve induces a variation of the curve. By the first variation formula, stationarity forces the integral of the squared mean curvature against each such function to vanish. The converse follows from the same formula. Each simple closed geodesic in the open strip therefore gives an embedded minimal hypertorus.

For the profile equation we allow~$m,k>0$ to be real. We call a stationary curve of~\eqref{eq:pq-weight} a \emph{profile}. Let~$\Phi=-\log\omega$ and set
\begin{equation*}
 A(X)=\Phi_X=d\tanh X\,,\qquad B(Y)=\Phi_Y=m\tan Y-k\cot Y\,.
\end{equation*}
The Euler equation is~$(\omega\gamma_\sigma)_\sigma=-\omega\nabla\Phi$. On an arc given by~$Y=Y(X)$ it becomes
\begin{equation}\label{eq:graph}
 \frac{Y''}{1+Y'^2}=A(X)Y'-B(Y)\,.
\end{equation}

We will also use round arclength~$\rho$ on~$\sph^2$. Put~$P=(a,b,z)$ and~$W=a^m b^k$. Then~$\omega\,d\sigma=W\,d\rho$. Since the Euclidean gradient~$R(P)=(m/a,k/b,0)$ of~$\log W$ satisfies~$R(P)\cdot P=N$, the spherical gradient is~$R(P)-NP$. Including the normal acceleration~$-P$ gives
\begin{equation}\label{eq:round}
 \frac{(WP_\rho)_\rho}{W}=R(P)-dP\,.
\end{equation}

\subsection{Intersection with the equator}
For integral multiplicities the two-piece property of Choe and Soret~\cite[Theorem~1.2]{ChS} gives the connectedness of the lift in either open hemisphere. In view of the transversality proved below, the closures of two distinct components would be properly embedded in the closed hemisphere with disjoint boundaries, contrary to Naff and Zhu~\cite[Theorem~4]{NZ}. We give a proof for real multiplicities using the distance comparison in~\cite[\S6.4]{NZ}.

\begin{lemma}[The two equatorial intersections]\label{lem:cut}
Let~$m,k>0$ and let~$\gamma$ be a simple closed profile. Then~$X$ has exactly one minimum~$l<0$ and one maximum~$r>0$. Both are nondegenerate. The two arcs joining them are graphs over~$(l,r)$.
\end{lemma}
\begin{proof}
At a critical point we have~$X_{\sigma\sigma}=-A(X)$. If~$X=X_\sigma=0$ at one point, uniqueness implies~$X\equiv0$, which is impossible for a regular closed curve in the strip. Hence the maximum is positive, the minimum is negative and all intersections with~$X=0$ are transverse.

Suppose that~$\gamma\cap\{z>0\}$ has two distinct components. By embeddedness and transversality their closures are disjoint. For~$P,Q$ on the respective components consider the quotient
\begin{equation*}
 \frac{1-P\cdot Q}{z_P z_Q}\,.
\end{equation*}
This is~$\cosh d_{\rm hyp}-1$, where~$d_{\rm hyp}$ is the distance between the images of~$P$ and~$Q$ under~$(a,b,z)\mapsto(1,a,b)/z$ in the hyperboloid model. The numerator has a positive lower bound. Thus the quotient takes its minimum~$c>0$ at interior points. At this pair~$F=1-P\cdot Q-cz_Pz_Q$ has a local minimum equal to zero.

Put~$D=P-Q$, $\delta=1-P\cdot Q=|D|^2/2$ and~$e=(0,0,1)$. For a unit tangent~$T$ at~$P$ put~$\lambda=(T\cdot e)/z_P$. Stationarity gives~$T\cdot D=\lambda\delta$. Reflection across~$D^\perp$ sends~$P$ to~$Q$ and~$T$ to~$U=T-\lambda D$. Thus~$U$ is unit, $U\cdot Q=0$, $U\cdot e=\lambda z_Q$ and
\begin{equation*}
 U\cdot(P+cz_Pe)=-\lambda\delta+c\lambda z_Pz_Q=0\,.
\end{equation*}
The vector~$P+cz_Pe$ has length greater than one and scalar product one with~$Q$. It follows that its orthogonal complement in~$T_Q\sph^2$ is one-dimensional. By the first variation with respect to~$Q$, this line is tangent to the second component. Thus~$U$ is a unit tangent there.

Parametrize the two arcs by round arclength with initial tangents~$T$ and~$U$, respectively. In the second derivative of~$F$ the tangential terms in~\eqref{eq:round} vanish by the first variation. Using~$T\cdot U+c(T\cdot e)(U\cdot e)=1$ and~$R\cdot e=0$, we have
\begin{align*}
 F''&=2d-2-R(P)\cdot Q-R(Q)\cdot P\\
 &=-m\frac{(a_P-a_Q)^2}{a_Pa_Q}-k\frac{(b_P-b_Q)^2}{b_Pb_Q}<0\,.
\end{align*}
Indeed, equality would imply~$a_P=a_Q$ and~$b_P=b_Q$, hence~$P=Q$ since~$z_P,z_Q>0$. This contradicts~$F''\geq0$. The same argument applies to~$z<0$. On the connected arc in~$z>0$ every critical point of~$X$ is a strict maximum. Thus there is exactly one. Similarly there is exactly one minimum on the other arc. This proves the lemma.
\end{proof}

In what follows~$m,k\geq1$. In Sections~\ref{sec:angles} and~\ref{pw:section} we consider an arbitrary simple closed profile.

\section{Extrema of the angle function}\label{sec:angles}

By Lemma~\ref{lem:cut} we may write~$\gamma$ away from the two vertical tangencies as the union of two graphs
\begin{equation*}
 Y=U(X)\,,\qquad Y=V(X)\,,\qquad U(X)>V(X)\,,\qquad l<X<r\,.
\end{equation*}
We extend~$U,V$ continuously to~$[l,r]$.
Interchanging the two factors, if necessary, we assume~$m\geq k$. Put~$\theta_0=\arctan\sqrt{k/m}$. It is the only zero of~$B$ in~$(0,\pi/2)$. In this section a prime on a graph denotes differentiation with respect to~$X$.

\begin{proposition}[Strict convexity]\label{prop:angular}
On~$\gamma$ the function~$Y$ has exactly two critical points, a maximum and a minimum. Both are nondegenerate. In the~$(X,Y)$-plane the curve~$\gamma$ is strictly convex and its curvature never vanishes.
\end{proposition}

Let~$\delta$ be the distance in the~$X$-coordinate from either endpoint. The nondegeneracy in Lemma~\ref{lem:cut} gives
\begin{equation*}
 U=Y_e+c\sqrt\delta+O(\delta)\,,\qquad V=Y_e-c\sqrt\delta+O(\delta)\,,\qquad c>0\,,
\end{equation*}
with smooth dependence on~$\sqrt\delta$. Hence~$U''<0<V''$ near both endpoints. For either graph we have, by~\eqref{eq:graph},
\begin{equation}\label{eq:angular-turn}
 Y''=-B(Y)\ \text{ at }Y'=0\,,\qquad
 Y'''=(1+Y'^2)(A'-B')Y'\ \text{ at }Y''=0\,.
\end{equation}
Here~$B'\geq N+2\sqrt{mk}>d\geq A'$. Moreover~$Y'=Y''=0$ would imply~$Y\equiv\theta_0$ by uniqueness. Thus the critical points are nondegenerate and finite in number. At a maximum~$Y>\theta_0$ and at a minimum~$Y<\theta_0$.

\subsection{Comparison with a Clifford hypersurface}

For a graph~$Y$ put
\begin{equation}\label{eq:support-angle}
 S=\sin^2Y-\tanh X\sin Y\cos Y\,Y'\,,\qquad Q=dS-k\,.
\end{equation}
For the Clifford profile given by~$a^2=m/d$ we have~$Q=1$. Denote the values of~$S$ on~$U$ and~$V$ by~$S_U$ and~$S_V$, respectively.

\begin{lemma}[The upper graph]\label{lem:angle-cliff}
If~$U'>0$ on~$(l,x_0]$ for some~$x_0>0$, then~$dS_U-k>1$ on this interval. If~$U$ has no interior local minimum, then~$dS_U-k>1$ on~$(l,r)$.
\end{lemma}

\begin{proof}
Take~$z=\tanh X$ as the independent variable and set~$H=(1+a_z^2+b_z^2)^{-1}$. By~\eqref{eq:pq-coord} and~\eqref{eq:round},
\begin{equation*}
 S=b^2-zbb_z\,,\qquad 1-S=a^2-zaa_z\,,\qquad Hbb_{zz}=-Q\,,\qquad Haa_{zz}=Q-1\,.
\end{equation*}
In fact, $z_\rho^2=H$, and subtracting~$a_z$ times the last component of~\eqref{eq:round} from the first gives~$Ha_{zz}=m/a-d(a-za_z)$. The equation for~$b$ follows in the same way.

Differentiation gives
\begin{align*}
 S_z&=S\,b_z/b+zQ/H\,,&
 -S_z&=(1-S)a_z/a+z(1-Q)/H\,,\\
 \frac{H_z}{2H}&=(1-Q)a_z/a+Qb_z/b\,.
\end{align*}
Differentiating the first identity once more and substituting the last one yields
\begin{equation}\label{eq:angle-support-ode}
 S_{zz}-\frac{d\,z}{H}S_z=
 \frac{2zQ(1-Q)}{H}\left(\frac{b_z}{b}-\frac{a_z}{a}\right)\,,
 \qquad \frac{b_z}{b}-\frac{a_z}{a}=\frac{Y_z}{\sin Y\cos Y}\,.
\end{equation}
On the upper graph~$S\to+\infty$ at both ends. In particular~$Q=1$ and~$S_z=0$ cannot hold simultaneously. Otherwise uniqueness in~\eqref{eq:angle-support-ode}, with~$H$ and~$Y$ fixed, gives~$S\equiv(k+1)/d$.

Suppose~$zY_z<0$. Then~$S>0$ and~$zb_z<0$. If~$S_z=0$, the first formula for~$S_z$ gives~$Q>0$. If in addition~$Q<1$ at this critical point, equation~\eqref{eq:angle-support-ode} gives~$S_{zz}<0$. Hence~$S$ admits no local minimum with~$Q\leq1$ on this part of the graph.

Under the second hypothesis~$U$ has only one maximum, by the endpoint slopes. Replacing~$X$ by~$-X$ if necessary, we may assume that it occurs at~$X\geq0$. Under either hypothesis~$U'>0$ on~$(l,0)$ and
\begin{equation*}
 S_z(0)=\sin U(0)\cos U(0)\,U'(0)\geq0\,.
\end{equation*}
If~$S_z(0)>0$, the minimum argument gives~$Q>1$ on~$(l,0]$. If~$S_z(0)=0$, then~$U(0)>\theta_0$, so~$S(0)>k/N$ and~$Q(0)>0$. Assume~$Q(0)<1$. The right hand side of~\eqref{eq:angle-support-ode} is negative just to the left of zero. Integrating the equation for~$S_z$ backwards from zero with a positive integrating factor, we obtain~$S_z>0$ there. Since~$S\to+\infty$ at the left endpoint, $S$ would have a local minimum with~$Q<1$. This is impossible. The case~$Q(0)=1$ has already been excluded.

For~$X>0$ and~$U'\geq0$ we have~$a_z<0$. At a first point with~$Q=1$ on this part of the graph we would have~$S_z=-(1-S)a_z/a>0$, a contradiction. This proves the first assertion. In the second case, to the right of the maximum of~$U$ we have~$zY_z<0$. The minimum argument and the limit at~$r$ give the conclusion.
\end{proof}

\subsection{Comparison of the two graphs}
We first consider an interval on which both graphs lie above the angle~$\theta_0$.

\begin{lemma}[Comparison above~$\theta_0$]\label{lem:angle-ratio}
On any open interval where~$U>V>\theta_0$ and~$S_U>(k+1)/d$, the function
\begin{equation*}
 \frac{G(V)}{G(U)}\,,\qquad G(y)=\sin^2 y-\frac{k}{N}\,,
\end{equation*}
has no local maximum.
\end{lemma}

\begin{proof}
For~$Y=U,V$, let~$R_Y=(\log G(Y))'$. Since~$B(y)\sin y\cos y=NG(y)$, we get~$2NY'=B(Y)R_Y$. From~\eqref{eq:graph} and~\eqref{eq:support-angle},
\begin{equation*}
 (G(Y))''-A(G(Y))'+2NG(Y)=2Y'^2(k+1-\sin^2Y-dS_Y)\,.
\end{equation*}
Consequently~$R_Y'=\mathcal F(X,Y,R_Y)$, where
\begin{align*}
 \mathcal F(X,y,R)&=AR-2N-R^2+\frac{R^2}{2N^2}\frac{B(y)^2}{G(y)}D(X,y,R)\,,\\
 D(X,y,R)&=\frac{m-k}{N}-\left(N+2-\frac{d\tanh X}{2}R\right)G(y)\,.
\end{align*}
By hypothesis~$D(X,U,R_U)=k+1-\sin^2 U-dS_U<0$. Since~$m\geq k$, this implies~$N+2-(d\tanh X)R_U/2>0$. Hence~$D(X,V,R_U)>D(X,U,R_U)$. On the other hand, for~$s=\sin^2 y>k/N$,
\begin{equation*}
 \frac{B(y)^2}{N^2G(y)}=\frac{s-k/N}{s(1-s)}
 =\frac{m/N}{1-s}-\frac{k/N}{s}
\end{equation*}
is positive and strictly increasing in~$s$. Consequently,
\begin{equation*}
 \mathcal F(X,V,R_U)-\mathcal F(X,U,R_U)\geq0
\end{equation*}
with strict inequality at each point where~$U'\ne0$. Taking the divided difference~$c(X)$ of~$\mathcal F(X,V,\cdot)$ at~$R_U,R_V$, continued by its derivative when they agree, we obtain
\begin{equation*}
 w'-c(X)w\geq0\,,\qquad w=R_V-R_U=\left(\log\frac{G(V)}{G(U)}\right)'\,.
\end{equation*}
As the zeros of~$U'$ are isolated, $w\exp(-\int c\,dX)$ is strictly increasing. At every zero of~$w$ the ratio has a strict minimum.
\end{proof}

\subsection{The critical points of the angle}

\begin{proof}[Proof of Proposition~\ref{prop:angular}]
Let~$W=U-V$. At a critical point of~$W$, equation~\eqref{eq:graph} gives
\begin{equation*}
 W''=-(1+U'^2)\bigl(B(U)-B(V)\bigr)<0\,.
\end{equation*}
Since~$W(l)=W(r)=0$, it has exactly one critical point~$c$. Changing~$X$ to~$-X$ if necessary, we may assume~$c\geq0$.

Assume that~$U$ admits a local minimum. Its first minimum lies between two maxima. On the component of~$\{U<\theta_0\}$ containing this minimum, let
\begin{equation*}
 h=\theta_0-U\,,\qquad g=\theta_0-V\,,\qquad C(v)=-B(\theta_0-v)\,.
\end{equation*}
Then~$0<h<g$ in the interior, and~$h$ vanishes at the two endpoints. Both~$h$ and~$g$ satisfy~\eqref{eq:graph} with~$B$ replaced by~$C$. For~$0<y<\theta_0$, $\tan^2y<k/m\leq1$ and
\begin{equation*}
 B''(y)=2(m\tan^4y-k)\cos y/\sin^3y<0\,.
\end{equation*}
Thus~$C$ is strictly convex, and~$C(0)=0$ implies that~$C(v)/v$ is strictly increasing.

At an interior maximum~$x$ of~$h/g$ set~$\lambda=h'/h=g'/g$. Then
\begin{align*}
 0\geq \frac{h''}{h}-\frac{g''}{g}
 ={}&(1+\lambda^2h^2)\left(\frac{C(g)}g-\frac{C(h)}h\right)\\
 &-\lambda^2(g^2-h^2)\left(A\lambda-\frac{C(g)}g\right)\,.
\end{align*}
It follows that~$A\lambda>C(g)/g>0$ and~$g''>0$. At~$x$, $W'=\lambda W$. Thus~$xW'(x)>0$, which gives~$0<x<c$ by the choice of~$c$. In particular~$V'(x)<0$ and~$V''(x)<0$.

Near~$l$ we have~$V'<0<V''$. If~$V'$ had no zero before~$x$, then every zero of~$V''$ on~$(l,x)$ would be an upward crossing by~\eqref{eq:angular-turn}, contrary to~$V''(x)<0$. Let~$s$ be the last zero of~$V'$ before~$x$. It is a nondegenerate maximum preceded by a minimum. Since~$U(s)>V(s)>\theta_0$, the point~$s$ precedes the component chosen above. Also~$U'(s)=W'(s)>0$. As~$U$ has no earlier minimum, we have~$U'>0$ on~$(l,s]$.

\smallskip\noindent\emph{Case 1.} $s>0$. By Lemma~\ref{lem:angle-cliff}, $S_U>(k+1)/d$ on~$(l,s]$. Let~$s_0$ be the last zero of~$V-\theta_0$ before~$s$. The function~$G(V)/G(U)$ vanishes at~$s_0$, is positive at~$s$ and has negative derivative there. Its maximum on~$[s_0,s]$ is attained in the interior, contrary to Lemma~\ref{lem:angle-ratio}.

\smallskip\noindent\emph{Case 2.} $s\leq0$. Denote the preceding minimum point of~$V$ by~$s_-$. Put~$L=V(s)$, $j(y)=\arctan(k/(m\tan y))$ and~$\alpha=j(L)<\theta_0$. For any primitive~$\mathcal B$ of~$B$ we claim that~$\mathcal B(L)\geq\mathcal B(\alpha)$. In fact, $B(j(y))=-B(y)$. Writing~$t=\tan y$, we obtain
\begin{equation*}
 \frac{d}{dy}\bigl(\mathcal B(y)-\mathcal B(j(y))\bigr)
 =B(y)(1+j'(y))=\frac{(m-k)(mt^2-k)^2}{t(m^2t^2+k^2)}\geq0\,.
\end{equation*}
Since~$j(\theta_0)=\theta_0$, integration from~$\theta_0$ to~$L$ proves the claim. On the other hand,
\begin{equation*}
 \left(\tfrac12\log(1+V'^2)+\mathcal B(V)\right)'=A V'^2<0
 \quad\text{on }(s_-,s)\,.
\end{equation*}
It follows that~$\mathcal B(V(s_-))>\mathcal B(L)\geq\mathcal B(\alpha)$. Since~$\mathcal B$ decreases below~$\theta_0$, we have~$V(s_-)<\alpha$.

For~$\alpha<y\leq L$ and~$v>y$ we claim
\begin{equation}\label{eq:shift-ratio}
 \frac{B(v)}{v-\alpha}>\frac{B(y)}{y-\alpha}\,.
\end{equation}
For~$y\leq\theta_0$ this follows from~$B(y)\leq0$ and the strict increase of~$B$. If~$\theta_0<y\leq L$, then~$j(y)\geq\alpha$. By the mean value theorem,
\begin{equation*}
 \frac{B(y)}{y-\alpha}
 =m\frac{\tan y-\tan j(y)}{y-\alpha}
 \leq m\sec^2 y<\frac{B(v)-B(y)}{v-y}\,,
\end{equation*}
which proves~\eqref{eq:shift-ratio}.

Let~$s_0\in(s_-,s)$ be the point where~$V=\alpha$. On~$[s_0,s]$ the quotient~$(V-\alpha)/(U-\alpha)$ is zero at~$s_0$, positive at~$s$ and has negative derivative at~$s$. At an interior maximum apply the preceding computation with~$h=V-\alpha$, $g=U-\alpha$ and~$C(v)=B(v+\alpha)$. By~\eqref{eq:shift-ratio}, $C(g)/g>C(h)/h$, so~$A\lambda>C(g)/g$ and~$U''=g''>0$. This contradicts~\eqref{eq:angular-turn}, since~$U'>0$ on~$(l,s]$ and~$U''<0$ near~$l$.

Thus~$U$ has no local minimum. Lemma~\ref{lem:angle-cliff} gives~$S_U>(k+1)/d$ on~$(l,r)$. If~$V$ had a local maximum, it would lie between two minima. On the component of~$\{V>\theta_0\}$ containing the maximum, $G(V)/G(U)$ would be positive and vanish at both ends, contradicting Lemma~\ref{lem:angle-ratio}. The endpoint slopes now give one maximum of~$U$ and one minimum of~$V$. By~\eqref{eq:angular-turn} and the endpoint signs, $U''<0<V''$ everywhere. At the two vertical tangencies the curvature is nonzero by Lemma~\ref{lem:cut}. This proves Proposition~\ref{prop:angular}.
\end{proof}

\section{Symmetry with respect to the equator}\label{pw:section}

By Proposition~\ref{prop:angular}, the minimum~$Y_l$ and the maximum~$Y_h$ of~$Y$ satisfy~$Y_l<\theta_0<Y_h$. For~$Y_l<Y<Y_h$ write the two points of the profile as
\begin{equation*}
 (f(Y),Y)\,,\qquad (-h(Y),Y)\,,\qquad f(Y)+h(Y)>0\,.
\end{equation*}
At this stage the signs of~$f$ and~$h$ are unknown. We adapt the comparison of Perdomo and Wei~\cite[Lemmas~2.4--2.6 and Theorem~2.7]{PW} for rotational self-shrinkers. In the present case the coefficient in~\eqref{pw:coefficient} is positive for any two multiplicities.

\begin{proposition}[Equatorial symmetry]\label{prop:equatorial-symmetry}
We have~$f=h$. In particular~$\gamma$ is symmetric with respect to~$X=0$.
\end{proposition}

\begin{proof}
For~$g=f$ or~$h$, the profile equation gives
\begin{equation}\label{pw:graph}
 (\arctan g')'=B(Y)g'-A(g)\,,
 \qquad A(g)=d\tanh g\,,\qquad B(Y)=m\tan Y-k\cot Y\,.
\end{equation}
Put~$W=f+h$, $w=f-h$, $r=f'$ and~$q_1=h'$. At a critical point of~$W$ we have
\begin{equation*}
 W''=-(1+r^2)\bigl(A(f)+A(h)\bigr)<0\,,
\end{equation*}
since~$A$ is odd and strictly increasing. As~$W$ is positive in the interior and vanishes at both ends, it has a unique critical point.

\smallskip\noindent\emph{The zeros of~$w$.}
Near either endpoint, the two values of~$X$ are~$X_0\pm c\sqrt\delta+O(\delta)$, where~$\delta$ denotes the distance in the~$Y$-coordinate from the endpoint. Here~$c>0$ and the expansions are smooth in~$\sqrt\delta$ by Proposition~\ref{prop:angular}. It follows that~$r,q_1$ tend to~$+\infty$ at~$Y_l$ and to~$-\infty$ at~$Y_h$, with~$r/q_1\to1$ at both ends. If~$w$ vanishes at an endpoint, then~$X_0=0$ and the profile meets~$X=0$ orthogonally there. Uniqueness for the geodesic equation gives the assertion.

Suppose~$f\not\equiv h$. By~\eqref{pw:graph} the zeros of~$w$ are interior and simple, hence finite in number. Set~$\psi=\arctan r-\arctan q_1$. Then~$\psi$ tends to zero at both ends and
\begin{equation*}
 \psi'=B(Y)(r-q_1)-\bigl(A(f)-A(h)\bigr)\,.
\end{equation*}
On an interval ending at~$Y_h$ on which~$w>0$ we have~$\psi>0$. Indeed, near~$Y_h$ we have~$B>0$. If~$\psi\leq0$ there, then~$r\leq q_1$ and~$\psi'<0$. Thus~$\psi$ would remain strictly decreasing up to~$Y_h$, contrary to its zero limit. Moreover~$\psi'<0$ at any zero of~$\psi$ on this interval. This proves the assertion on the entire interval. Similarly, on an interval starting at~$Y_l$ on which~$w>0$, we have~$\psi<0$. These two conclusions exclude~$w>0$ on~$(Y_l,Y_h)$. Interchanging~$f$ and~$h$ also excludes~$w<0$ there.

Let~$t$ be the last zero of~$w$. By changing~$X$ to~$-X$, we may assume that~$w>0$ on~$(t,Y_h)$. Then~$r>q_1$ on~$[t,Y_h)$, where strictness at~$t$ follows from simplicity. We shall prove~$B(t)<0$.

\smallskip\noindent\emph{A first order equation.}
Put~$\mu=N/d$, $\Omega(Y)=\cos^m Y\sin^k Y$ and~$C(v)=(\cosh v)^{-N}$. For~$g=f,h$ define
\begin{equation*}
 P_g=\frac{\Omega C(g)g'}{\sqrt{1+g'^2}}\,,\qquad
 Q_g=\frac{\Omega C(g)A(g)}{\sqrt{1+g'^2}}\,,\qquad
 T_g=\mu Q_g-BP_g\,.
\end{equation*}
Since~$\Omega'/\Omega=-B$, $C'/C=-\mu A$ and~$A'=d+(\mu-1)A^2$, equation~\eqref{pw:graph} gives
\begin{equation*}
 P_g'=-(1+\mu g'^2)Q_g\,,\qquad Q_g'=dP_g-B(1+g'^2)Q_g\,.
\end{equation*}
Consequently
\begin{align}
 T_g'-\frac{B}{N}T_g&=-\Lambda P_g\,,\label{pw:flux}\\
 \Lambda=B'-N-\frac{B^2}{N}
 &=\frac{mk}{N}(\tan Y+\cot Y)^2>0\,.\label{pw:coefficient}
\end{align}
Set~$M=P_f-P_h$, $Z=T_f-T_h$ and~$\Gamma=\Omega^{1/N}$. Since~$f=-h$ at~$Y_h$ and~$C$ is even, the limits of~$M$ and~$Z$ at~$Y_h$ are zero. Multiplying~\eqref{pw:flux} by~$\Gamma$ and integrating, we obtain
\begin{equation}\label{pw:integral}
 \Gamma(Y) Z(Y)=\int_Y^{Y_h} \Gamma(v)\Lambda(v)M(v)\,dv\,.
\end{equation}

We show that~$M>0$ throughout~$[t,Y_h)$. With~$L(u)=u/\sqrt{1+u^2}$ we have
\begin{equation*}
 M/\Omega=C(f)\bigl(L(r)-L(q_1)\bigr)+\bigl(C(f)-C(h)\bigr)L(q_1)\,.
\end{equation*}
The first term is positive. Since~$f^2-h^2=wW\geq0$, we have~$C(f)\leq C(h)$. Thus~$M>0$ at~$t$ and wherever~$q_1\leq0$, in particular near~$Y_h$. If~$M$ has a last zero~$v_0\in(t,Y_h)$, then~$M'(v_0)\geq0$ and~$Z(v_0)>0$ by~\eqref{pw:integral}. At~$v_0$ we have~$r>q_1>0$, $P_f=P_h=P_*>0$. Applying~$P_g'+Q_g=-\mu g'A(g)P_g$ to~$f,h$ gives
\begin{equation*}
 M'+Z/\mu=-\mu P_*\bigl(rA(f)-q_1 A(h)\bigr)<0\,,
\end{equation*}
since~$f=(W+w)/2>0$ and~$rA(f)-q_1A(h)=(r-q_1)A(f)+q_1(A(f)-A(h))>0$. This is a contradiction. Hence~$M>0$ and~\eqref{pw:integral} gives~$Z(t)>0$.

\smallskip\noindent\emph{The sign of~$B(t)$.}
Suppose~$B(t)\geq0$. At~$t$ we have~$f=h=u=W(t)/2>0$, so
\begin{equation*}
 0<Z=\mu\Omega C(u)A(u)
 \left(\frac{1}{\sqrt{1+r^2}}-\frac{1}{\sqrt{1+q_1^2}}\right)-BM\,.
\end{equation*}
It follows that~$r^2<q_1^2$. Since~$r>q_1$, this implies~$W'(t)<0$, and thus~$W'<0$ on~$[t,Y_h)$ by the unique maximum property. For
\begin{equation*}
 E_g=\tfrac12\log(1+g'^2)+d\log\cosh g
\end{equation*}
we have~$E_g'=Bg'^2$ by~\eqref{pw:graph}. Hence
\begin{equation*}
 (E_f-E_h)'=B(Y)(r-q_1)W'<0\qquad\text{on }(t,Y_h)\,.
\end{equation*}
But~$E_f(t)-E_h(t)<0$ and~$E_f-E_h\to0$ as~$Y\uparrow Y_h$, since~$r/q_1\to1$ and~$f(Y_h)=-h(Y_h)$. This contradiction proves~$B(t)<0$.

Replace~$Y$ by~$-Y$, $B$ by~$\widetilde B(s)=-B(-s)$ and~$\Omega$ by~$\widetilde\Omega(s)=\Omega(-s)$. The signs of~$\widetilde B$ at the new endpoints are again negative on the left and positive on the right. Moreover~$\widetilde\Lambda(s)=\Lambda(-s)>0$. Applying the preceding argument to the reversed interval, we obtain~$B(t_1)>0$ at the first zero~$t_1$ of~$w$ in the original interval. This contradicts~$t_1\leq t$ and the strict increase of~$B$.
\end{proof}

\section{An estimate for the width of the profile}\label{sec:strip}

Let~$0<l<h<\pi/2$ and let~$g\in C^0([l,h])\cap C^\infty((l,h))$ be positive in~$(l,h)$ with~$g(l)=g(h)=0$. We call the union of the two graphs~$X=\pm g(Y)$, $l\leq Y\leq h$, a \emph{graphical double} if it is a smooth closed geodesic meeting~$X=0$ orthogonally at both endpoints of the positive graph.

It follows from Lemma~\ref{lem:cut} and Propositions~\ref{prop:angular} and~\ref{prop:equatorial-symmetry} that every simple closed profile is a graphical double. Moreover, $g''<0$ and~$B(l)<0<B(h)$. In the following we impose no order on~$m,k$.

Put~$X_*=\max g$ and~$Y_l=l$, $Y_h=h$. The width of the profile in the~$X$-direction is~$2X_*$. For width estimates in the equal multiplicity case and for admissible profiles with integral multiplicities, see~\cite[Lemma~3.2]{Nifa} and~\cite[Proposition~5.2]{Zhang}, respectively. Perdomo and Wei~\cite[Proposition~3.2 and Lemma~5.1]{PW} estimated the width of rotational self-shrinkers. Here we compare~$\dot b$ and~$a\dot b-b\dot a$ in round arclength to obtain the strict bound in~\eqref{eq:strip-bound}.

Orient the right half from~$(0,Y_l)$ to~$(0,Y_h)$. With respect to Euclidean arclength~$\sigma$ set
\begin{equation*}
 u=X_\sigma\,,\qquad v=Y_\sigma\,,\qquad
 \kappa=A v-Bu\,,\qquad z=\tanh X\,.
\end{equation*}
Then~$u_\sigma=-\kappa v$, $v_\sigma=\kappa u$ and~$v>0$ in the interior. The point~$X=X_*$, where~$(u,v)=(0,1)$, divides this half into the lower and the upper arc. In the interior of the lower arc~$t=dY/dX=v/u>0$.

\begin{lemma}[Width estimate]\label{lem:strip}
On the lower arc~$\chi=-Q=k-dS$ is positive and strictly increasing for~$0\leq X<X_*$, and~$\lim_{X\uparrow X_*}\chi=+\infty$. At every interior point of the right half, including the point~$X=X_*$, we have
\begin{equation}\label{eq:strip-bound}
 v-z\kappa>0\,,\qquad
 \frac{z}{v}\leq\frac{\sinh X}{v}\leq \sinh X_*<\frac{1}{\sqrt N}\,.
\end{equation}
In particular~$-B(Y_l)>\sqrt N$ and~$B(Y_h)>\sqrt N$.
\end{lemma}

\begin{proof}
The proof of Lemma~\ref{lem:angle-cliff} is independent of the order of the multiplicities. It gives~$Q>1$ on the upper graph. Interchanging the two factors replaces~$Y,S,Q$ by~$\pi/2-Y,1-S,1-Q$, respectively. Thus~$Q<0$ on the lower graph. On the lower arc~$S_z=0$ at~$X=0$ by symmetry. In its interior~$z>0$, $Y_z>0$ and~$Q<0$. Integrating~\eqref{eq:angle-support-ode} with a positive integrating factor gives~$S_z<0$. Finally~$v/u\to+\infty$ as~$X\uparrow X_*$. The assertion on~$\chi$ follows from~\eqref{eq:support-angle}.

A dot will denote differentiation with respect to round arclength~$\rho$. Since~$H=\dot z^2$, the formulas~$Haa_{zz}=Q-1$ and~$Hbb_{zz}=-Q$ in Lemma~\ref{lem:angle-cliff} imply
\begin{equation*}
 a_{zz}<0<b_{zz}\ \text{ on the lower arc}\,,\qquad
 b_{zz}<0<a_{zz}\ \text{ on the upper arc}\,,
\end{equation*}
away from~$X=X_*$. At the equator~$a_z=b_z=0$. Since~$z$ increases on the lower arc and decreases on the upper arc, we obtain~$\dot a<0<\dot b$ on the open right half. At~$X=X_*$ these signs follow directly from~$(\dot a,\dot b)=(-\sin Y,\cos Y)$.

Put~$W=a^mb^k$, $\Delta=a\dot b-b\dot a=v\sech X$, $K=k/b-db$ and~$D=ka/b-mb/a=-B(Y)$. By~\eqref{eq:round},
\begin{equation*}
 \frac{d}{d\rho}(W\dot b)=WK\,,\qquad \frac{d}{d\rho}(W\Delta)=WD\,.
\end{equation*}
Set~$J=W(\Delta K-\dot b D)$. Since~$\dot K=-(k/b^2+d)\dot b$ and~$\dot D=-(k/b^2+m/a^2)\Delta$, the terms containing~$KD$ cancel and
\begin{equation}\label{eq:strip-wronskian}
 \dot J=W(\Delta\dot K-\dot b\dot D)
 =\left(\frac{m}{a^2}-d\right)W\Delta\dot b\,.
\end{equation}
At both ends~$\Delta=\dot b=0$, so~$J$ vanishes there. In the interior~$W\Delta\dot b>0$ and~$m/a^2-d$ is strictly increasing. By Rolle's theorem this coefficient vanishes exactly once. Hence~$J$ first decreases and then increases, and~$J<0$ throughout the interior. Substituting~$\dot b=v\cos Y-zu\sin Y$ gives
\begin{equation*}
 J/W=\sin Y\bigl((N-d\sech^2 X)v-zB(Y)u\bigr)=\sin Y(z\kappa-v)\,.
\end{equation*}
Thus~$v-z\kappa>0$. At~$X=X_*$ we obtain~$1-d\tanh^2 X_*>0$, or equivalently~$\sinh X_*<1/\sqrt N$. Furthermore,
\begin{equation*}
 \left(\frac{\sinh X}{v}\right)_\sigma
 =\frac{\cosh X\,u}{v^2}(v-z\kappa)\,,
\end{equation*}
and the maximum is attained at~$X=X_*$. By~$v_\sigma=\kappa u$, the limits of~$\sinh X/v$ at the two ends are~$1/(-B(Y_l))$ and~$1/B(Y_h)$, respectively. This proves the lemma.
\end{proof}

\section{The shooting equations}\label{sec:jacobi}

\subsection{The first vertical tangent}

Let~$0<\lambda<\theta_0$. Consider the profile through~$(0,\lambda)$ with initial tangent~$(1,0)$. Denote its tangent angle by~$\alpha$ and put~$u=\cos\alpha$, $v=\sin\alpha$, $z=\tanh X$. With respect to Euclidean arclength the equations are
\begin{equation}\label{eq:jac-arc}
 X_\sigma=u\,,\qquad Y_\sigma=v\,,\qquad \alpha_\sigma=\kappa=A v-Bu\,.
\end{equation}
Suppose that~$\alpha(L)=\pi/2$ and~$0<\alpha<\pi/2$ on~$(0,L)$. Set
\begin{equation*}
 H(\lambda)=X(L)\,,\qquad c(\lambda)=Y(L)\,.
\end{equation*}
Since~$\alpha_\sigma(0)=-B(\lambda)>0$ and~$\alpha_\sigma(L)=A(H)>0$, both endpoint crossings are transverse. On each compact subinterval of~$(0,L)$ the angle stays a positive distance from~$0$ and~$\pi/2$. Smooth dependence for~\eqref{eq:jac-arc} and the implicit function theorem therefore preserve the first hit and give smooth functions~$L,H,c$ of~$(\lambda,m,k)$ locally. Let
\begin{equation}\label{eq:jac-G}
 \Delta B=B(Y)-B(\lambda)\,,\quad C=B'(Y)\,,\quad
 G=Cv^2-2\Delta B\,u(\kappa-zv)\,.
\end{equation}
Here~$A'$ and~$B'$ denote derivatives in~$X$ and~$Y$, respectively. We adapt the Wronskian argument of Perdomo and Wei~\cite[Lemmas~4.2--4.3]{PW}.  The term~$-zv$ in~\eqref{eq:jac-G} comes from~$A''=-2zA'$.

\begin{proposition}[Derivatives of the terminal coordinates]\label{prop:jac-criterion}
If~$G>0$ on~$(0,L)$, then~$H'(\lambda)>0$ and~$c'(\lambda)>1$.
\end{proposition}

\begin{proof}
Put~$T=(u,v)$, $\nu=(-v,u)$ and~$\delta=(\log\omega)_\sigma=-Au-Bv$. At fixed~$\sigma$ write
\begin{equation*}
 \partial_\lambda(X,Y)=\tau T+\zeta\nu\,.
\end{equation*}
Differentiating in~$\sigma$ gives~$\tau_\sigma=\kappa\zeta$ and~$\zeta_\sigma=\partial_\lambda\alpha-\kappa\tau$. On the other hand, by~\eqref{eq:jac-arc},
\begin{equation*}
 \kappa_\sigma=(A'-C)uv-\delta\kappa\,,\qquad
 \partial_\lambda\kappa=(A'-C)uv\tau-(A'v^2+Cu^2)\zeta-\delta\,\partial_\lambda\alpha\,.
\end{equation*}
Eliminating~$\partial_\lambda\alpha$ and~$\tau$, we obtain the Jacobi equation
\begin{equation}\label{eq:jac-field}
 \zeta_{\sigma\sigma}+\delta\zeta_\sigma+(\kappa^2+A'v^2+Cu^2)\zeta=0\,,
 \qquad \zeta(0)=1\,,\quad \zeta_\sigma(0)=0\,.
\end{equation}
Since the terminal time depends on~$\lambda$, differentiation of~$\alpha(L(\lambda),\lambda)=\pi/2$ gives
\begin{equation*}
 0=\zeta_\sigma(L)+A(H)\bigl(\tau(L)+L'(\lambda)\bigr)\,.
\end{equation*}
At~$\sigma=L$ we have~$T=(0,1)$, $\nu=(-1,0)$. It follows that
\begin{equation}\label{eq:jac-end}
 H'(\lambda)=-\zeta(L)\,,\qquad c'(\lambda)=\tau(L)+L'(\lambda)=-\frac{\zeta_\sigma(L)}{A(H)}\,.
\end{equation}

To estimate the two terminal values of~$\zeta$ and~$\zeta_\sigma$, put
\begin{equation*}
 \Psi=\kappa u\zeta-v\zeta_\sigma\,,\qquad
 \Theta=Av-B(\lambda)u=\kappa+\Delta B\,u\,,\qquad
 \varphi=u-\frac{A\Delta B}{A'v}\,.
\end{equation*}
We have~$\Theta>0$. By~\eqref{eq:jac-field} and the formulas for~$\kappa_\sigma,u_\sigma,v_\sigma$,
\begin{equation*}
 \Psi_\sigma+\delta\Psi=A'v\zeta\,,\qquad
 \Theta_\sigma+\delta\Theta=A'uv-A\Delta B=A'v\varphi\,.
\end{equation*}
Using~$A''=-2z A'$ in~$(A/A')'=1+2z A/A'$ gives
\begin{equation*}
 v_\sigma\varphi-v\varphi_\sigma
 =\kappa+\Delta B\,u+\frac{A}{A'}\left(Cv+2z\Delta B\,u-\frac{2\kappa u\Delta B}{v}\right)
 =\Theta+\frac{A G}{A'v}\,.
\end{equation*}
Put~$Z=\Psi/\Theta$ and~$\mathcal W=\omega(\Theta\zeta-\Psi\varphi)/v$. Combining the last identities and using~$v_\sigma\zeta-v\zeta_\sigma=\Psi$, we obtain
\begin{equation}\label{eq:jac-W}
 \mathcal W_\sigma=\frac{\omega A}{A'v^3}\Psi G\,,\qquad
 Z_\sigma=\frac{A'v^2}{\omega\Theta^2}\mathcal W\,.
\end{equation}
At the initial point~$v\sim-B(\lambda)\sigma$, $A=O(\sigma)$ and~$\Delta B=O(\sigma^2)$. In particular~$\varphi=1+O(\sigma^2)$. By~\eqref{eq:jac-field}, $\zeta=1+O(\sigma^2)$ and~$\Psi,\Theta=-B(\lambda)+O(\sigma^2)$. Thus~$\Theta\zeta-\Psi\varphi=O(\sigma^2)$ and~$\lim_{\sigma\downarrow0}\mathcal W=0$.

We have~$Z(0)=1$. Before a first zero of~$Z$, equation~\eqref{eq:jac-W} gives~$\mathcal W_\sigma>0$ and hence~$Z_\sigma>0$. This excludes such a zero. Consequently
\begin{equation*}
 c'(\lambda)=-\frac{\zeta_\sigma(L)}{A(H)}=Z(L)>1\,.
\end{equation*}
For the other derivative, observe that~$(u-\zeta)/v\to0$ as~$\sigma\downarrow0$ and
\begin{equation*}
 \left(\frac{u-\zeta}{v}\right)_\sigma
 =\frac{\Psi-\kappa}{v^2}
 =\frac{(Z-1)\Theta+\Delta B\,u}{v^2}>0\,.
\end{equation*}
At~$\sigma=L$ the quotient equals~$-\zeta(L)=H'(\lambda)$. This proves the proposition.
\end{proof}

\subsection{Matching of the two arcs}
We shoot from~$(0,\lambda_-)$ and~$(0,\lambda_+)$ with initial tangent~$(1,0)$, where~$0<\lambda_-<\theta_0<\lambda_+<\pi/2$. For the upper arc we take~$\widetilde Y=\pi/2-Y$ and exchange~$m$ and~$k$. We consider pairs for which each arc, in its own coordinates, reaches~$\alpha=\pi/2$ at some~$L>0$ with~$0<\alpha<\pi/2$ on~$(0,L)$. Denote the lower terminal coordinates by~$(H_-,c_-)$. If~$(\widetilde H,\widetilde c)$ denote the lower terminal coordinates in the exchanged variables, then
\begin{equation*}
 H_+(\lambda_+)=\widetilde H(\pi/2-\lambda_+)\,,\qquad
 c_+(\lambda_+)=\pi/2-\widetilde c(\pi/2-\lambda_+)\,.
\end{equation*}
It follows that~$H_+'<0$ and~$c_+'>1$ whenever the comparison in Proposition~\ref{prop:jac-criterion} applies to the exchanged arc.

For the matching of two shooting families in the rotational self-shrinker problem, see~\cite[\S9]{PW}. Here the matching equations are~$H_-=H_+$ and~$c_-=c_+$. If the comparison applies to both arcs, the Jacobian determinant with respect to~$(\lambda_-,\lambda_+)$ is
\begin{equation*}
 \det\frac{\partial(H_--H_+,c_--c_+)}{\partial(\lambda_-,\lambda_+)}
 =H_+'c_-'-H_-'c_+'<0\,.
\end{equation*}
In particular such a matching pair is isolated and persists under small changes of~$m$ and~$k$.

\section{Estimates for the shooting derivatives}\label{sec:sign}

In this section we prove~$G>0$ on the two open arcs of a graphical double. It suffices to consider the lower arc for both orders of~$m,k$. We consider separately~$Y\leq\theta_0$ and~$Y\geq\theta_0$, as in the division used in~\cite[Lemma~5.3 and Proposition~8.1]{PW}.

\subsection{Comparison below the equilibrium angle}\label{sec:lower-negative}

Write~$Y_l=\lambda$. Along the open lower arc set~$t=dY/dX=v/u>0$, $z=\tanh X$ and
\begin{equation*}
 T=Nzt-B\,,\qquad C=B'\,,\qquad \Lambda=C-N-B^2/N=\frac{mk}{N\sin^2Y\cos^2Y}\,.
\end{equation*}
Then~$\kappa-zv=uT$. With~$\Delta B=B(Y)-B(Y_l)$, equation~\eqref{eq:jac-G} reads
\begin{equation*}
 G=u^2(Ct^2-2T\Delta B)\,.
\end{equation*}
Here~$\Lambda$ is the coefficient in~\eqref{pw:coefficient}. When~$B\leq0$, $T>0$. We compare~$Ct^2/(2T)$ with~$\Delta B$ by differentiation.

\begin{lemma}[A differential inequality]\label{lem:lower-negative}
Consider a lower arc of~\eqref{eq:jac-arc} as in Section~\ref{sec:jacobi}, with~$m,k\geq1$. Suppose that~$z/v<1/\sqrt N$ at every interior point with~$B\leq0$. At each such point~$Z=Ct^2/(2T)$ satisfies
\begin{equation}\label{eq:positive-der}
 \frac{d}{dY}(Z-\Delta B)
 =\frac{Ct^2}{2T^2}\left[
 \Lambda+T\left(\frac{C'}C-B-(N-2)\frac zt\right)
 +\left(1+\frac1N\right)T^2\right]>0\,.
\end{equation}
In particular~$Z>\Delta B$ at every such point.
\end{lemma}

\begin{proof}
Using~$v=t/\sqrt{1+t^2}$ and~\eqref{eq:graph}, we have
\begin{equation*}
 z_Y=\frac{1-z^2}{t}\,,\qquad
 t_Y=\frac{1+t^2}{t}(T+zt)\,,\qquad
 T_Y=N-C+NzT/t+Nzt(T+zt)\,.
\end{equation*}
Multiplying~$(Z-\Delta B)_Y$ by~$2T^2/(Ct^2)$ gives~$TC'/C+2Tt_Y/t-T_Y-2T^2/t^2$. Substituting the above formulas and using~$Nzt=T+B$ gives the equality in~\eqref{eq:positive-der}.

It remains to determine the sign of the expression in brackets. Put
\begin{equation*}
 U=\frac{\cot Y}{\sqrt N}\,,\quad V=\frac{\tan Y}{\sqrt N}\,,\quad
 h=U-V\,,\quad w=-\frac B{\sqrt N}=kU-mV\geq0\,,\quad
 g=kU^2+mV^2\,.
\end{equation*}
Then~$C=N(1+g)$ and, since~$UV=1/N$,
\begin{equation*}
 g=1+hw\,,\qquad
 D=-\frac{C'}{\sqrt N C}=\frac{2(hg+2w/N)}{1+g}\,,\qquad
 |h|<\sqrt g\,.
\end{equation*}
Since~$g-h^2=(k-1)U^2+(m-1)V^2+2/N>0$, the last inequality is strict. Put~$R=\sqrt N zt$ and~$P=T/\sqrt N=R+w$. Using~$\Lambda=Ng-w^2$, the bracket in~\eqref{eq:positive-der} divided by~$N$ becomes
\begin{align*}
 &P^2+(w-D)P+g+\frac{P^2-w^2}{N}
 -\left(1-\frac2N\right)P\frac{\sqrt N z}{t}\\
 &\hspace{35mm}>P^2+(w-D-1)P+g\,.
\end{align*}
Here we have used~$P>w\geq0$ and~$\sqrt N z/t<1/\sqrt{1+t^2}<1$. In particular the inequality is strict also when~$N=2$. The last quadratic is~$(P-\sqrt g)^2+(2\sqrt g-1+w-D)P$.

Since~$g\geq2\sqrt{mk}/N\geq2/N$ and~$1\geq2/N$, we have
\begin{equation*}
 1+g-4/N\geq |g-1|\,,\qquad |g-1|=|h|w\leq\sqrt g\,w\,.
\end{equation*}
Using~$(1+\sqrt g)^2\geq4\sqrt g$, we obtain
\begin{align*}
 (1+g)(2\sqrt g-1+w-D)
 &=2g(\sqrt g-h)+(1+g-4/N)w-(\sqrt g-1)^2\\
 &\geq 2g(\sqrt g-h)+3(\sqrt g-1)^2>0\,.
\end{align*}
Indeed, $(1+g-4/N)w\geq(g-1)^2/\sqrt g$ and~$h<\sqrt g$. Thus~$(Z-\Delta B)_Y>0$. At~$Y_l$ we have~$t\to0$, $T\to-B(Y_l)>0$ and~$\Delta B\to0$. Hence~$Z>\Delta B$ in the asserted range.
\end{proof}

\subsection{Comparison above the equilibrium angle}\label{sec:projection}

For~$B\geq0$ we estimate the normal projection~$u\sin Y$ and then complete a square in~$G$ (cf.~\cite[Lemma~7.1 and Proposition~8.1]{PW}).

Let~$Y_l=\lambda$, $a_0=-B(Y_l)$, $C=B'$, $\chi=k-dS$ and~$\chi_0=k-d\sin^2Y_l$. Recall the estimates of Lemma~\ref{lem:strip},
\begin{equation}\label{eq:proj-hyp}
 \chi\geq \chi_0>0\,,\qquad \chi_z\geq0\,,\qquad z/v<1/\sqrt N\,,\qquad a_0>\sqrt N\,.
\end{equation}

\begin{lemma}[The normal projection]\label{lem:projection}
Let~$m,k\geq1$. Let~$(X,Y,\alpha)$ be a solution of~\eqref{eq:jac-arc} with initial data~$(0,Y_l,0)$. Suppose that~$\alpha(L)=\pi/2$, and that~$0<\alpha<\pi/2$ and~\eqref{eq:proj-hyp} hold on~$(0,L)$. At every interior point where~$B\geq0$ one has
\begin{equation}\label{eq:proj-bound}
 a_0 u\sin Y<\sqrt{k}\,,\qquad
 G=Cv^2-2(B+a_0)u(\kappa-zv)>0\,.
\end{equation}
\end{lemma}

\begin{proof}
Put
\begin{equation*}
 s=\sin^2 Y\,,\qquad s_0=\sin^2 Y_l\,,\qquad r=k/N\,,\qquad
 \eta=k-Ns_0=\chi_0+s_0\,.
\end{equation*}
Thus~$a_0=\eta/\sqrt{s_0(1-s_0)}$, and~$B\geq0$ is equivalent to~$s\geq r$. By~\eqref{eq:jac-arc}, $u_Y=-\kappa$. Using~$\chi+s\geq\eta$, we get
\begin{equation*}
 -(\log u)_Y=\frac{\kappa}{u}=\frac{\chi+s}{\sin Y\cos Y}\geq\eta(\log\tan Y)_Y\,.
\end{equation*}
Integrating from~$Y_l+\varepsilon$ and letting~$\varepsilon\downarrow0$, we use~$u(Y_l)=1$ to obtain~$u\leq(\tan Y_l/\tan Y)^\eta$. Multiplying its square by~$a_0^2s/k$, we have
\begin{equation}\label{eq:proj-u}
 \frac{a_0^2u^2s}{k}\leq\frac{\eta^2}{k(1-s_0)}
 \left(\frac{s}{s_0}\right)^{1-\eta}
 \left(\frac{1-s}{1-s_0}\right)^\eta\,.
\end{equation}

\smallskip\noindent\emph{Case 1.} $\eta\geq1$. The right hand side of~\eqref{eq:proj-u} decreases with~$s$. For~$s\geq r$ it is bounded above by its value at~$r$, which is
\begin{equation*}
 \frac{a_0^2}{N}\left(1+\frac{\eta}{m s_0}\right)^{-\eta}<1\,.
\end{equation*}
Indeed, Bernoulli's inequality gives
\begin{equation*}
 \left(1+\frac{\eta}{m s_0}\right)^\eta
 \geq 1+\frac{\eta^2}{m s_0}>\frac{\eta^2}{(m+\eta)s_0}=\frac{a_0^2}{N}\,.
\end{equation*}

\smallskip\noindent\emph{Case 2.} $0<\eta<1$. Since~$a_0^2>N$, we obtain
\begin{equation*}
 \eta^2>Ns_0(1-s_0)=\frac{(k-\eta)(m+\eta)}{m+k}\geq\frac{1-\eta^2}{2}\,,
\end{equation*}
where the last inequality follows from the monotonicity of~$xy/(x+y)$ in~$x,y>0$, with~$x=k-\eta$ and~$y=m+\eta$. In particular~$2\eta>1$.

In this case we estimate~$s/s_0$ at a maximum of~$u\sin Y$. Let~$F(X)=\sin Y(X)$ and~$t=v/u$. By~\eqref{eq:graph}, $t_X=(1+t^2)(\chi+s)/(\sin Y\cos Y)$. It follows that
\begin{equation*}
 F_{XX}=F+\frac{\chi(1+t^2)}{F}\,,\qquad
 \left(\log\frac{1+t^2}{F}\right)_X=\frac{t(2\chi+3s-1)}{\sin Y\cos Y}>0\,.
\end{equation*}
In fact, $2\chi+3s\geq2\eta+s_0>1$. Since~$\chi_X\geq0$ and~$F_X>0$ in the interior, $F_{XX}$ is increasing. Consequently~$F_X$ is convex. Integrating the chord inequality~$F_X(x)\leq xF_X(X)/X$ for~$0\leq x\leq X$, where~$F_X(0)=0$, gives
\begin{equation*}
 F(X)-F(0)\leq XF_X(X)/2\,.
\end{equation*}

Let~$uF$ attain its maximum on the closed arc. Since~$u(L)=0$, the maximum is attained either at the initial point or in the interior. In the latter case~$(u\sin Y)_Y=0$ gives~$\kappa/u=\cot Y$, so
\begin{equation*}
 dzt=B+\cot Y=m\tan Y-(k-1)\cot Y\leq(d-2)\tan Y\,.
\end{equation*}
Since~$X=\arctanh z\leq z/(1-z^2)$ and~$z^2<1/N\leq2/d$, it follows that
\begin{equation*}
 \frac{XF_X}{F}=Xt\cot Y\leq\left(1-\frac2d\right)\frac Xz<1\,.
\end{equation*}
Thus~$F\leq2F(0)$ at the maximum. This holds also for an initial maximum. We can therefore use~$s/s_0\leq4$ in~\eqref{eq:proj-u} at this point. Since~$k(1-s_0)=k(m+\eta)/(m+k)\geq(1+\eta)/2\geq\sqrt\eta$ by monotonicity in~$m,k$, we obtain
\begin{equation*}
 \frac{a_0^2u^2s}{k}\leq\eta^{3/2}\cdot 4^{1-\eta}
 \leq\exp\bigl((\log 4-3/2)(1-\eta)\bigr)<1\,.
\end{equation*}

This proves the first inequality of~\eqref{eq:proj-bound} in both cases. If~$B\geq0$, then~$m\tan^2Y\geq k$. Consequently
\begin{equation*}
 C-N=m\tan^2Y+k\cot^2Y\geq k/\sin^2Y>a_0^2u^2\,.
\end{equation*}
By~$v^2\leq1$ and~\eqref{eq:proj-hyp},
\begin{align*}
 \frac{G}{v^2}
 &= C-2(B+a_0)u\left(N\frac{z}{v}-B\frac{u}{v^2}\right)\\
 &> C-2\sqrt N(B+a_0)u+2B(B+a_0)u^2\\
 &=\bigl(\sqrt N-(B+a_0)u\bigr)^2+B^2u^2+C-N-a_0^2u^2>0\,.\qedhere
\end{align*}
\end{proof}

\subsection{The derivatives at a matching pair}
We now apply the two estimates to the arcs of a closed profile.

\begin{proposition}[The matching determinant]\label{prop:match}
For any graphical double with real~$m,k\geq1$, the terminal coordinates at the first vertical tangencies satisfy
\begin{equation*}
 H_-'>0\,,\qquad H_+'<0\,,\qquad c_-'>1\,,\qquad c_+'>1\,.
\end{equation*}
In particular the matching determinant is strictly negative.
\end{proposition}
\begin{proof}
Consider the open lower arc. By Lemma~\ref{lem:strip} the hypotheses of both comparisons hold. For~$B\leq0$, Lemma~\ref{lem:lower-negative} gives~$G=2Tu^2(Z-\Delta B)>0$. For~$B\geq0$ the positivity follows from Lemma~\ref{lem:projection}. Thus Proposition~\ref{prop:jac-criterion} gives~$H_-'>0$ and~$c_-'>1$. The same proof in the exchanged coordinates of Section~\ref{sec:jacobi} gives~$H_+'<0$ and~$c_+'>1$. The determinant is~$H_+'c_-'-H_-'c_+'<0$.
\end{proof}

\section{Compactness and uniqueness of the closed profile}\label{sec:close}

\subsection{Behavior near a singular orbit}
On an arc on which~$v>0$, write~$X=g(Y)$ and put~$w(Y)=\cos^mY\sin^kY$. From~$u_Y=-\kappa$ and~$w_Y=-Bw$ we obtain
\begin{equation}\label{eq:arc-flux}
 P=wu\,,\qquad P_Y=-wA(g)v\,,\qquad g_Y=u/v\,.
\end{equation}

Let~$K$ be a nonempty compact subset of~$[1,\infty)^2$ and fix~$0<b<\min_K\theta_0$. We first prove the following claim.

\smallskip\noindent\emph{Claim.} For all sufficiently small~$\lambda>0$, the solution of~\eqref{eq:jac-arc} starting at~$(0,\lambda,0)$ has its first vertical tangent before reaching~$Y=b$, uniformly for~$(m,k)\in K$.

\smallskip
In fact, for~$0<\lambda<b$ consider the solution up to the first occurrence of~$Y=b$ or~$\alpha=\pi/2$. Since~$B<0$ and~$\alpha_\sigma=Av-Bu>0$ before this time, $Y_\sigma=v$ increases from zero. One of the two events must occur in finite time. Indeed, after any positive time~$v$ is bounded below by a positive constant, and the position has bounded speed.

Fix~$0<a<b$. Put~$w_*=\min_{K\times[a,b]}w>0$, $d_*=\min_K d$ and~$C=d_*w_*(b-a)/2$. Suppose that the solution reaches~$Y=b$ at or before its first vertical tangent for
\begin{equation*}
 0<\lambda<\min\{w_*/2,C/2,a\exp(-2/C)\}\,.
\end{equation*}
Then~$0\leq P\leq w(\lambda)\leq\lambda$, since~$k\geq1$. On~$[a,b]$ this gives~$u\leq1/2$ and~$v\geq1/2$. By~\eqref{eq:arc-flux} and monotonicity of~$g$,
\begin{equation*}
 P(a)=P(b)+\int_a^b d\,w\tanh(g)v\,dY\geq C\tanh(g(a))>0\,.
\end{equation*}
Since~$\arctanh s\leq2s$ for~$0\leq s\leq1/2$ and~$P(a)<C/2$, we obtain~$g(a)\leq\arctanh(P(a)/C)\leq2P(a)/C$. But~$w(Y)\leq Y$, $v\leq1$ and~$P(Y)\geq P(a)$ for~$\lambda<Y<a$, so integration from~$\lambda+\varepsilon$ followed by~$\varepsilon\downarrow0$ gives
\begin{equation*}
 g(a)\geq P(a)\log(a/\lambda)>2P(a)/C\,.
\end{equation*}
This contradiction proves the claim.

\begin{lemma}[Compactness]\label{lem:compact}
For~$(m,k)$ in a compact subset of~$[1,\infty)^2$, the graphical doubles form a compact family in the smooth topology on their right halves parametrized at constant speed on~$[0,1]$.
\end{lemma}
\begin{proof}
Consider a sequence of graphical doubles. Passing to a subsequence, we may assume that the multiplicities converge. Denote the two equatorial angles by~$l,h$ and the rightmost point by~$(X_*,c)$. Integrating~\eqref{eq:arc-flux} from~$l$ to~$h$ and using~$u(l)=1$, $u(h)=-1$ and~$A(g)\leq dX_*$, we have
\begin{equation}\label{eq:height-flux}
 w(l)+w(h)=\int_l^h wA(g)v\,dY\leq dX_*\pi/2\,.
\end{equation}
We show that the two endpoints stay away from the singular orbits. If~$l\to0$, then~$c\to0$ by the claim, as~$b$ can be taken arbitrarily small. On the lower arc we then have~$B\leq B(c)<0$. Consequently,
\begin{equation*}
 X_*=\int_0^{\pi/2}\frac{u}{\kappa}\,d\alpha
 \leq\frac{\pi}{2(-B(c))}\longrightarrow0\,.
\end{equation*}
Since~$h>\theta_0$ and~$\min_K\theta_0>0$, \eqref{eq:height-flux} implies~$h\to\pi/2$. Applying the claim to the upper arc with~$m$ and~$k$ interchanged gives~$\pi/2-c\to0$, a contradiction. The same argument with the factors interchanged excludes~$h\to\pi/2$. Now~\eqref{eq:height-flux} gives a positive lower bound for~$X_*$, while Lemma~\ref{lem:strip} gives an upper bound.

Let~$L_0$ be the Euclidean length of the right half. By monotonicity on the two arcs,
\begin{equation*}
 2X_*\leq L_0\leq 2X_*+h-l\,.
\end{equation*}
We may assume that~$L_0$ and the initial data converge. In the parameter~$\sigma/L_0$ the solutions stay in a compact subset of the regular region. Equation~\eqref{eq:jac-arc} gives uniform bounds for all derivatives. Passing to a further subsequence, we obtain a smooth solution of the limiting equation.

The limiting angle is nondecreasing from~$0$ to~$\pi$. By Lemma~\ref{lem:strip}, the limiting endpoint curvatures~$-B(l)$ and~$B(h)$ are at least~$\sqrt N$. Hence~$0<\alpha<\pi$ in the interior, where~$Y_\sigma>0$. As~$X_{\sigma\sigma}=-\alpha_\sigma\sin\alpha\leq0$, the zero endpoint values and the positive maximum give~$X>0$ in the interior. Reflection in~$X=0$ and uniqueness for the geodesic equation yield a smooth graphical double.
\end{proof}

\subsection{The initial pair of multiplicities}

\begin{lemma}[The case~$m=k=1$]\label{lem:equal}
For~$m=k=1$ there is exactly one graphical double.
\end{lemma}
\begin{proof}
Carlotto and Schulz~\cite[proof of Theorem~1.1]{CS} start at~$Y=\pi/4$ and shoot towards the equator. We shall start at the equator. To do so, we first prove that every graphical double is symmetric with respect to~$Y=\pi/4$.

\smallskip\noindent\emph{Step 1. Symmetry.}
For~$-X_*<X<X_*$ let~$f$ and~$-h$ be the upper and lower values of~$Y-\pi/4$, respectively. We extend~$f,h$ continuously to the endpoints. Both functions are even and strictly concave. They satisfy~\eqref{eq:graph} with~$B$ replaced by~$\beta(y)=2\tan(2y)$. If~$f(X_*)=h(X_*)$, both values are zero and the symmetry follows by uniqueness at the vertical tangent.

Otherwise we may suppose that~$f>h$ near~$X_*$. On the last interval of this inequality in~$(0,X_*)$, we have~$f'>h'$ as in the proof of Proposition~\ref{prop:equatorial-symmetry}. Indeed, $\arctan f'-\arctan h'$ tends to zero at~$X_*$ and its derivative is
\begin{equation*}
 A(X)(f'-h')-\beta(f)+\beta(h)\,,
\end{equation*}
which is strictly negative wherever~$f'\leq h'$. The interval cannot extend to~$0$. If~$f(0)>h(0)$, evenness and the equation give~$f''(0)<h''(0)$, and if~$f(0)=h(0)$, uniqueness gives~$f=h$.

Let~$x_0>0$ be the last intersection. By uniqueness, $f'(x_0)>h'(x_0)$. For a solution~$\varphi$ put
\begin{equation*}
 \mathcal E(\varphi)=\tfrac12\log(1+\varphi'^2)+\int_0^{\varphi}\beta(t)\,dt\,.
\end{equation*}
Since~$f'+h'<0$ on~$(0,X_*)$, the difference~$\mathcal E(f)-\mathcal E(h)$ is negative at~$x_0$ and has derivative~$A(X)(f'-h')(f'+h')<0$ on~$(x_0,X_*)$. But this difference tends to zero at~$X_*$, since~$f(X_*)=-h(X_*)$, $\beta$ is odd and~$f'/h'\to1$ by nondegeneracy of the vertical tangent. This contradiction proves the symmetry.

\smallskip\noindent\emph{Step 2. Existence.}
For~$0<\lambda<\pi/4$ consider the solution with initial data~$(0,\lambda,0)$. Stop at the first occurrence of~$Y=\pi/4$ or~$\alpha=\pi/2$. As in the proof of the claim, $\kappa=Av-Bu>0$ before exit, and the exit time is finite. At~$Y=\pi/4$ we have~$Y_\sigma>0$, and at~$\alpha=\pi/2$ we have~$\alpha_\sigma=A(X)>0$. Thus both intersections are transverse. In the simultaneous case the exit time is locally the minimum of two smooth hitting times. It follows that the function
\begin{equation*}
 D(\lambda)=Y_{\rm exit}-\pi/4+\pi/2-\alpha_{\rm exit}
\end{equation*}
is continuous. Its zeros are precisely the simultaneous intersections. At such a zero the arc meets both lines~$X=0$ and~$Y=\pi/4$ orthogonally. Reflection in the two lines gives a graphical double. Conversely, by Step~1 and strict convexity, the rightmost point of any double lies on~$Y=\pi/4$, so each double determines exactly one zero.

By the claim, $D(\lambda)<0$ for small~$\lambda$. If the vertical tangent occurs at or before~$Y=\pi/4$, then~$\kappa\leq d+|B(\lambda)|$ up to the exit time. Hence
\begin{equation*}
 \pi/4-\lambda\geq\int_0^{\pi/2}\frac{\sin\alpha}{d+|B(\lambda)|}\,d\alpha
 =\frac{1}{d+|B(\lambda)|}\,.
\end{equation*}
This is impossible for~$\lambda$ sufficiently close to~$\pi/4$. Hence~$D(\lambda)>0$ there and~$D$ has a zero.

\smallskip\noindent\emph{Step 3. Uniqueness.}
Let~$\lambda_0$ be any zero of~$D$. By transversality the ordinate~$c(\lambda)$ of the first vertical tangent is smooth near~$\lambda_0$, continuing the arc past~$Y=\pi/4$ if necessary. When the vertical tangent comes first we have~$D=c(\lambda)-\pi/4<0$. When~$Y=\pi/4$ comes first, $D>0$ and~$c(\lambda)>\pi/4$ since~$Y_\sigma>0$ near the simultaneous intersection. Thus~$D$ and~$c(\lambda)-\pi/4$ have the same sign near~$\lambda_0$.

By Proposition~\ref{prop:match}, $c'(\lambda_0)>1$. Hence~$D$ changes sign from negative to positive at each zero. We have used the local agreement of signs with~$c(\lambda)-\pi/4$ and do not need differentiability of~$D$. If there were two zeros, the zero set between them, including the endpoints, would be compact and discrete, hence finite. Two consecutive zeros would give opposite signs on the intervening interval, a contradiction.
\end{proof}

\subsection{Uniqueness of the profile and proof of Theorem~\ref{thm:main}}

\begin{proposition}\label{thm:real}
For any real numbers~$m,k\geq1$, there exists exactly one simple closed geodesic in~$(\mathcal S,\omega^2(dX^2+dY^2))$ up to reparametrization. Its part in~$X>0$ is a strictly concave graph~$X=g(Y)$ on an interval~$(l,h)$. The other part is its reflection in~$X=0$. The endpoint angles~$l,h$ depend smoothly on~$(m,k)$ and admit local smooth extensions at the boundary of~$[1,\infty)^2$.
\end{proposition}

\begin{proof}[Proof of Proposition~\ref{thm:real}]
By Lemma~\ref{lem:cut} and Propositions~\ref{prop:angular} and~\ref{prop:equatorial-symmetry}, it suffices to prove that there is exactly one graphical double. Join~$(1,1)$ to~$(m,k)$ by a line segment. We show that the number of graphical doubles is constant along this segment. For continuation of simple roots in the equal multiplicity case, see Nifa~\cite[Lemma~4.4 and \S4.4]{Nifa}. Here we use two initial values and the determinant of Proposition~\ref{prop:match}.

A graphical double determines an ordered pair~$(\lambda_-,\lambda_+)=(l,h)$ by taking the right half from bottom to top. Conversely, for a given pair the arcs are determined by~\eqref{eq:jac-arc}. Consider the map
\begin{equation*}
 (\lambda_-,\lambda_+)\longmapsto (H_--H_+,c_--c_+)\,.
\end{equation*}

At a double we have~$\alpha_\sigma(L)=A(X_*)>0$ for each arc in its own shooting coordinates. Consequently, the first vertical tangencies depend smoothly on~$\lambda_-,\lambda_+$ and the multiplicities. By Proposition~\ref{prop:match} the Jacobian determinant of the above map is negative. The implicit function theorem gives a unique smooth family of matching pairs in a neighborhood of the given double. The differential equations extend smoothly to an open parameter neighborhood also when~$m=1$ or~$k=1$.

We verify that the nearby matching pairs give graphical doubles. After reversal of the upper arc, the two arcs meet with the same unit tangent~$(0,1)$ and hence join smoothly by uniqueness. On each original arc the curvature in its own shooting coordinates has a positive minimum, including the endpoints. Rescaling each interval to~$[0,1]$, we see that this property persists. Thus in these coordinates each angle increases strictly from~$0$ to~$\pi/2$. The joined arc is a positive graph meeting~$X=0$ orthogonally at both ends. Its reflection completes a smooth embedded double.

For fixed multiplicities the set of doubles is compact by Lemma~\ref{lem:compact} and discrete by local uniqueness. Hence it is finite. The finitely many local families exhaust all nearby solutions. Otherwise, a sequence outside their neighborhoods would converge along a subsequence to a double for the original multiplicities, a contradiction. This argument applies also when the original set is empty. The number of doubles is therefore locally constant along the segment, and equals one by Lemma~\ref{lem:equal}. By uniqueness the local smooth choices of the two endpoint angles agree on overlaps in~$[1,\infty)^2$.
\end{proof}

\begin{proof}[Proof of Theorem~\ref{thm:main}]
By Lemma~\ref{lem:top} the quotient of the hypersurface is a simple closed curve in the regular strip. In view of~\eqref{eq:pq-weight}, minimality means that the curve is a geodesic for~$(m,k)=(p-1,q-1)$. Proposition~\ref{thm:real} gives precisely one such curve. Conversely, its inverse image under the orbit map is, by~\eqref{eq:pq-coord}, a smooth embedded minimal hypersurface of the required topology. Proposition~\ref{prop:equatorial-symmetry} gives the symmetry with respect to the equator.
\end{proof}

\end{document}